\documentclass{article}
\usepackage[utf8]{inputenc}
\usepackage{graphicx}
\usepackage{setspace}
\usepackage{amssymb}
\usepackage{amsmath}
\usepackage{amsthm}
\usepackage{xcolor}
\usepackage{gensymb}
\usepackage{mathrsfs}
\usepackage{indentfirst}
\usepackage{float}
\usepackage{tikz}
\usepackage{tkz-graph}
\usepackage{tkz-berge}
\usepackage{array}
\usepackage{diagbox}
\usepackage{tabu}

\newtheoremstyle{cited}
  {}{}{}{}{\bfseries}{.}{ }
  {\thmname{#1}\thmnumber{ #2}\thmnote{ {\normalfont #3}}}
\theoremstyle{cited}
\newtheorem{theorem}{Theorem}
\newtheorem{lemma}{Lemma}

\newcommand{\tikzgraph}[1]{
\begin{tikzpicture}[scale=1.5]
\GraphInit[vstyle=Simple]
\tikzset{VertexStyle/.style = {shape = circle,fill = black,inner sep=0pt,minimum size = 5pt}}
#1
\end{tikzpicture}
}

\title{Two-distance embeddings in $\mathbb{R}^d$ with fixed clique covering number}
\author{Roman Pervutinskiy, Oleg R. Musin}
\date{}

\begin{document}

\maketitle

\begin{abstract}
We introduce the function $\dim_2(\{n_1, \dots, n_c\})$ that gives the minimum dimension of a two-distance embedding of a graph with prescribed clique sizes and clique covering number. We give several bounds on this function and observations on the corresponding constructions and relate it to known problems in combinatorial designs.
\end{abstract}

\section{Introduction}

The central object of our study is a function $\dim_2(G)$ of an undirected graph, defined as the minimum~$d$ for which there exists an embedding $f : V(G) \to \mathbb{R}^d$ such that
$$
\|f(u) - f(v)\| =
\begin{cases}
1, & \text{if $\{u, v\} \in E(G)$} \\
a > 1, & \text{otherwise}
\end{cases}
$$

We distinguish embeddings with $a > 1$ from those with $a < 1$; after rescaling, the minimum dimension in the latter case is $\dim_2(\overline{G})$.

The value of $\dim_2(G)$ can be computed straightforwardly. Label the vertices of $G$ by $1, \dots, n$. Consider the following matrix:
$$
x_{ij} =
\begin{cases}
1, & \text{if $\{i, j\} \in E(G)$} \\
t, & \text{otherwise}
\end{cases}
$$
$$
A_G(t) = 
\begin{pmatrix}
0 & 1 & 1 & \cdots & 1 \\
1 & 0 & x_{12} & \cdots & x_{1n} \\
1 & x_{21} & 0 & \cdots & x_{2n} \\
\vdots & \vdots & \vdots & \ddots & \vdots \\
1 & x_{n1} & x_{n2} & \cdots & 0 \\
\end{pmatrix}
$$

Define $C_G(t) = \det(A_G(t))$. This is a parametrized Cayley--Menger determinant; up to a sign, it is the \textit{discriminating polynomial} of \cite{ES}.

\begin{theorem}[\cite{ES}]\label{thm:dim2-graph}
$\dim_2(G) = n - \mu(G) - 1$, where $\mu(G)$ is the multiplicity of the smallest real root of $C_G(t)$ greater than $1$, or $0$ if no such root exists.
\end{theorem}

\medskip

The clique covering number $\theta(G)$ is the minimum number of cliques in $G$ needed to cover the vertices of~$G$. A two-distance embedding of $G$ in $\mathbb R^{\dim_2(G)}$ with $\dim_2(G) + 1 < \theta(G)$ gives a counterexample to Borsuk's conjecture: a subset has smaller diameter if and only if it is a clique in the short-distance graph.

The following families illustrate the gap between $\theta(G)$ and $\dim_2(G)$:

\begin{itemize}
    \item A complete multipartite graph $K_{n_1,n_2,\dots,n_m}$ with $m\ge2$, $n_1\ge2$, and
$$n_1 = \dots = n_k > n_{k+1} \ge \dots \ge n_m$$
satisfies \cite{Musin}:
$$\theta(K_{n_1,n_2,\dots,n_m}) = n_1$$
$$\dim_2(K_{n_1,n_2,\dots,n_m}) = \sum_{i=1}^m n_i - \max(k, 2)$$
    \item A Johnson graph $J(n, k)$ with $2 \le k \le \frac{n}{2}$ satisfies \cite{Jorgensen, BH}:
$$\theta(J(n, k)) \le \binom{n - 2}{k - 1}$$
$$\dim_2(J(n, k)) = \binom{n}{k - 1} - 1$$
\end{itemize}

\medskip

In contrast to $\dim_2(G)$, computing $\theta(G)$ is NP-hard, and exact values are unknown for many graph families. This prompts us to examine the behavior of $\dim_2(G)$ when $\theta(G)$ is fixed.

The simplest case is $\theta(G) = 1$, with $G = K_n$. Trivially, $\dim_2(K_n) = n - 1$, with an embedding given by a regular $(n-1)$-dimensional unit simplex.

\medskip

Consider a graph $G$ formed from two disjoint cliques of sizes $n$ and $m$, with $n \ge m$. The value of $\dim_2(G)$ depends on which edges we add between them:

\begin{itemize}
    \item if we add no edges, then $\dim_2(G) = n + m - 1$ \cite{ES};
    \item if we add all edges, then $\dim_2(G) = \dim_2(K_{n+m}) = n + m - 1$;
    \item if we add \textit{some} edges, then $\dim_2(G)$ may be smaller than $n + m - 1$.
\end{itemize}

Denote by $\dim_2(\{n, m\})$ the minimum value of $\dim_2(G)$ over all ways of adding edges between these two cliques.

\medskip

Analogously to the case $\theta(G) = 2$, consider a graph $G$ formed from $c$ disjoint cliques of sizes $n_1, \dots, n_c$. Denote by $\dim_2(\{n_1, \dots, n_c\})$ the minimum value of $\dim_2(G)$ over all ways of adding edges between the cliques while keeping $\theta(G)=c$.

The condition $\theta(G)=c$ is restrictive. While in the case $c=2$ the only way to add edges between two cliques such that $\theta(G)$ decreases is never the only optimal one, for larger values of $c$ this condition may exclude some optimal graphs.

\section{Behavior of $\dim_2(\{n, m\})$}

\subsection{Trivial upper bound}

\begin{theorem}\label{thm:two-clique-upper}
For $n \ge 2$, $\dim_2(\{n, n\}) \le n$.
\end{theorem}

\textit{Proof}. Let the vertices of $G$ be numbered $1, \dots, 2n$, with the first $n$ vertices corresponding to the first clique and the last $n$ vertices to the second. Add exactly $n$ edges to the graph: $\{i, i + n\}$ for every $1 \le i \le n$. The resulting graph $G$ is the Cartesian product of $K_n$ and $K_2$.

Let $p_1, \dots, p_n$ be a unit simplex in $\mathbb{R}^{n-1}\times\{0\}\subset\mathbb{R}^n$, and let $e_n$ be the last standard basis vector. Define the embedding $f$ by
$$
f(v) =
\begin{cases}
p_v, & \text{if $v \le n$} \\
p_{v-n} + e_n, & \text{otherwise}
\end{cases}
$$

$f(V(G))$ is a two-distance set with $a = \sqrt{2}$. $\qed$

Another construction that works for every $n$ is the short-distance graph of an $n$-dimensional cross-polytope:
$$
f(v) =
\begin{cases}
\frac{\sqrt{2}}{2} e_v, & \text{if $v \le n$} \\
-\frac{\sqrt{2}}{2} e_{v-n}, & \text{otherwise}
\end{cases}
$$

\begin{figure}[H]
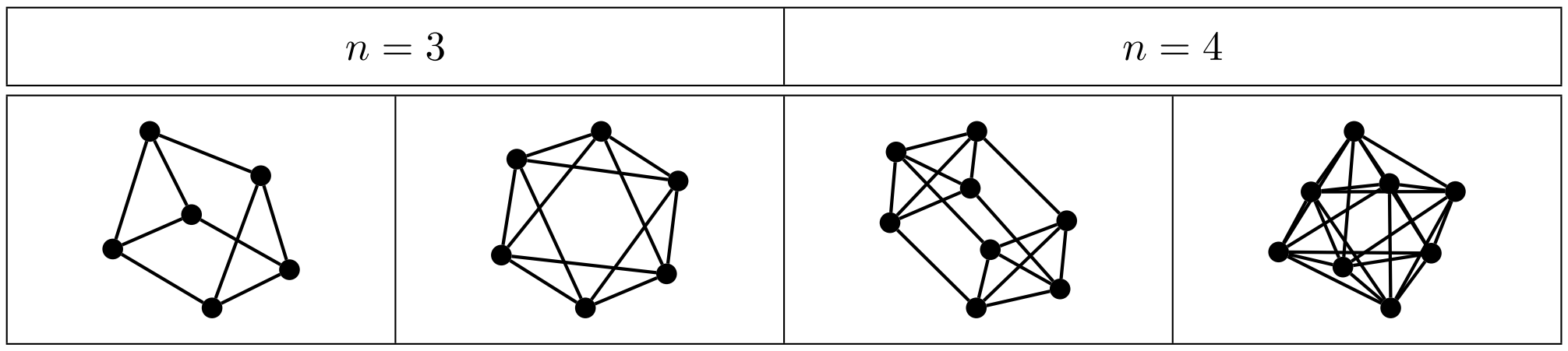

\centering
\tabulinesep=\tabcolsep
\begin{tabu} to 0.8\textwidth { |X[c,m]|X[c,m]|X[c,m]|X[c,m]| }
\hline
\multicolumn{2}{|c|}{$n = 3$} &
\multicolumn{2}{c|}{$n = 4$}
\\
\hline\hline
\tikzgraph{
\Vertex[x=0.2097cm,y=1.0cm]{v0}
\Vertex[x=0.4457cm,y=0.5286cm]{v1}
\Vertex[x=0.0cm,y=0.3338cm]{v2}
\Vertex[x=0.8376cm,y=0.7491cm]{v3}
\Vertex[x=1.0cm,y=0.2165cm]{v4}
\Vertex[x=0.5619cm,y=0.0cm]{v5}
\Edge[](v0)(v1)
\Edge[](v0)(v2)
\Edge[](v0)(v3)
\Edge[](v1)(v2)
\Edge[](v1)(v4)
\Edge[](v2)(v5)
\Edge[](v3)(v4)
\Edge[](v3)(v5)
\Edge[](v4)(v5)
}
&
\tikzgraph{
\Vertex[x=0.4755cm,y=0.0cm]{v0}
\Vertex[x=0.0cm,y=0.2991cm]{v1}
\Vertex[x=0.0874cm,y=0.8428cm]{v2}
\Vertex[x=0.9347cm,y=0.1931cm]{v3}
\Vertex[x=1.0cm,y=0.7191cm]{v4}
\Vertex[x=0.5649cm,y=1.0cm]{v5}
\Edge[](v0)(v1)
\Edge[](v0)(v2)
\Edge[](v0)(v3)
\Edge[](v0)(v4)
\Edge[](v1)(v2)
\Edge[](v1)(v3)
\Edge[](v1)(v5)
\Edge[](v2)(v4)
\Edge[](v2)(v5)
\Edge[](v3)(v4)
\Edge[](v3)(v5)
\Edge[](v4)(v5)
}
&
\tikzgraph{
\Vertex[x=0.4543cm,y=0.678cm]{v0}
\Vertex[x=0.0cm,y=0.4828cm]{v1}
\Vertex[x=0.0346cm,y=0.8836cm]{v2}
\Vertex[x=0.4918cm,y=1.0cm]{v3}
\Vertex[x=0.9622cm,y=0.1074cm]{v4}
\Vertex[x=0.4883cm,y=0.0cm]{v5}
\Vertex[x=0.5677cm,y=0.3299cm]{v6}
\Vertex[x=1.0cm,y=0.4938cm]{v7}
\Edge[](v0)(v1)
\Edge[](v0)(v2)
\Edge[](v0)(v3)
\Edge[](v0)(v4)
\Edge[](v1)(v2)
\Edge[](v1)(v3)
\Edge[](v1)(v5)
\Edge[](v2)(v3)
\Edge[](v2)(v6)
\Edge[](v3)(v7)
\Edge[](v4)(v5)
\Edge[](v4)(v6)
\Edge[](v4)(v7)
\Edge[](v5)(v6)
\Edge[](v5)(v7)
\Edge[](v6)(v7)
}
&
\tikzgraph{
\Vertex[x=0.3637cm,y=0.2314cm]{v0}
\Vertex[x=0.1836cm,y=0.6575cm]{v1}
\Vertex[x=0.6343cm,y=0.0cm]{v2}
\Vertex[x=1.0cm,y=0.6592cm]{v3}
\Vertex[x=0.0cm,y=0.3168cm]{v4}
\Vertex[x=0.4272cm,y=1.0cm]{v5}
\Vertex[x=0.8636cm,y=0.3101cm]{v6}
\Vertex[x=0.6268cm,y=0.7047cm]{v7}
\Edge[](v0)(v1)
\Edge[](v0)(v2)
\Edge[](v0)(v3)
\Edge[](v0)(v4)
\Edge[](v0)(v5)
\Edge[](v0)(v6)
\Edge[](v1)(v2)
\Edge[](v1)(v3)
\Edge[](v1)(v4)
\Edge[](v1)(v5)
\Edge[](v1)(v7)
\Edge[](v2)(v3)
\Edge[](v2)(v4)
\Edge[](v2)(v6)
\Edge[](v2)(v7)
\Edge[](v3)(v5)
\Edge[](v3)(v6)
\Edge[](v3)(v7)
\Edge[](v4)(v5)
\Edge[](v4)(v6)
\Edge[](v4)(v7)
\Edge[](v5)(v6)
\Edge[](v5)(v7)
\Edge[](v6)(v7)
}
\\
\hline
\end{tabu}
\caption{Constructions for $n = 3, 4$}
\end{figure}

For a more general construction, consider a symmetric 2-design with parameters $(n,k,\lambda)$. It consists of $n$ blocks $B_1, \dots, B_n \subseteq [n]$, each of size $k$, with every pair of distinct blocks intersecting in $\lambda$ elements. It necessarily satisfies
$$k(k-1)=\lambda(n-1)$$

Take a unit simplex $p_1, \dots, p_n$ centered at $0$. Define $q_1, \dots, q_n$ by
$$q_j = \frac{1}{\sqrt{k - \lambda}}\sum_{i\in B_j} p_i$$

It follows that
$$\|q_i-q_j\|^2=\frac{1}{k-\lambda}\cdot
\left\|
\sum_{r\in B_i\setminus B_j}p_r-
\sum_{r\in B_j\setminus B_i}p_r
\right\|^2
=\frac{2(k-\lambda)}{2(k-\lambda)}=1$$

$$\|p_i-q_j\|^2=
\begin{cases}
\dfrac{n-1}{n}-\dfrac{n-k}{n\sqrt{k-\lambda}}, & i\in B_j,\\
\dfrac{n-1}{n}+\dfrac{k}{n\sqrt{k-\lambda}}, & i\notin B_j
\end{cases}
$$

Thus $q_1, \dots, q_n$ form a unit simplex in the span of $\{p_i\}$, with two distinct cross distances to the $p_i$. Adding a vector $h$ perpendicular to this span to every $q_j$ makes the smaller cross distance equal to $1$. The larger squared distance is then
$$a^2 = 1 + \frac{1}{\sqrt{k-\lambda}}$$

Note that the both basic constructions are special cases of this construction:
\begin{itemize}
    \item $k = 1$, $\lambda = 0$ gives a prism;
    \item $k = n - 1$, $\lambda = n - 2$ gives a cross-polytope.
\end{itemize}

\medskip

Let $\#(n)$ count the isomorphism classes of graphs on $2n$ vertices that admit a partition into two $n$-cliques and satisfy $\dim_2(G)\le n$ and $\theta(G)=2$.

\begin{figure}[H]
\centering
\begin{tabu} to 0.7\textwidth { |c|*{12}{X[c,m]|} }
\hline
$n$ & 3 & 4 & 5 & 6 & 7 & 8 & 9 & 10 & 11 & 12 & 13 & 14 \\ \hline
$\#(n)$ & 2 & 2 & 3 & 3 & 4 & 28 & 2 & 2 & 4 & 2 & 4 & 2 \\ \hline
\end{tabu}
\caption{Number of constructions up to $n = 14$\protect\footnotemark}
\end{figure}
\footnotetext{The values in this and following figures were obtained using an exact backtracking algorithm implemented in SageMath.}

The unexpectedly high value of $\#(8)$ is due to Lisoněk's construction of a $45$-point two-distance set in $\mathbb{R}^8$ \cite{Lisonek}. All $28$ graphs are induced subgraphs of its short-distance graph $G_{45}$.

\subsection{Value of $\dim_2(\{n, 2\})$}

Trivially, $\dim_2(\{n, m\}) \le \dim_2(\{n, m + 1\})$. By Theorem~\ref{thm:two-clique-upper}, $\dim_2(\{n, m\}) \le n$. Therefore, in the case $c = 2$, we are interested in the conditions under which $\dim_2(\{n, m\}) = n-1$. In other words, we need to add $m$ points to an $(n-1)$-dimensional regular simplex. This construction has been thoroughly investigated in \cite{NS}. However, we impose some additional conditions, which lead to slightly different results.

\medskip

The case $m = 1$ is trivial:

\begin{theorem}\label{thm:one-point}
For $n \ge 2$, $\dim_2(\{n, 1\}) = n - 1$.
\end{theorem}

\textit{Proof}. Let an additional vertex be connected to all vertices of the clique except the first. To obtain the embedding, take a unit simplex $p_1, \dots, p_n$ and add a point $q$ by reflecting $p_1$ through the hyperplane that contains $p_2, \dots, p_n$. $\qed$

\medskip

\begin{lemma}[{\cite[Proposition~2.1]{NS}}]\label{lem:simplex-extension}
Let $p_1, \dots, p_n \in \mathbb{R}^{n-1}$ be a unit simplex centered at $0$. For $1\le k\le n-1$, there exists a unique point $q \in \mathbb{R}^{n-1}$ at distance $1$ from $p_1, \dots, p_k$ and at distance $a > 1$ from the remaining points of the simplex. Set $\alpha = a^2 - 1$; then
$$q = \alpha (p_1 + \dots + p_k)$$
\begin{equation} \label{eq:quadratic}
k(n-k) \alpha^2 - 2(n-k) \alpha - (n+1) = 0 
\end{equation}
\end{lemma}

\medskip

There is a classic result that gives a restriction on the possible ratios of distances in two-distance sets.

\begin{theorem}[(Larman--Rogers--Seidel) \cite{LRS}]\label{thm:lrs}
Let $X$ be a two-distance set in $\mathbb{R}^d$ with distances $1$ and $a > 1$. If $|X|>2d+3$, then its LRS ratio $s = a^2/(a^2-1)$ is an integer.
\end{theorem}

Neumaier sharpened the cardinality threshold to $|X| \ge 2d + 2$ \cite{Neumaier}. However, in our case the conclusion of Theorem~\ref{thm:lrs} already holds for $d+3$ points:

\begin{lemma}\label{lem:lrs-integrality}
Consider two additional points $q_1, q_2$ with respective neighborhood sizes $k_1, k_2$ and the same $\alpha$ as in Lemma~\ref{lem:simplex-extension}. If $\|q_1-q_2\|=1$, then the LRS ratio
\[
s=\frac{a^2}{a^2-1}=1+\frac{1}{\alpha}
\]
is an integer.
\end{lemma}

\textit{Proof}. Let $b$ be the number of their common neighbors in the reference simplex.
The condition $\|q_1 - q_2\|^2 = 1$ yields
\begin{equation}\label{eq:distance}
(s-1)^2 = \frac{n(k_1 + k_2) - (k_1 - k_2)^2}{2n} - b
\end{equation}

Since $\alpha$ is the same for $q_1, q_2$, there are at most two possible values of $k$. Rewriting \eqref{eq:quadratic} in terms of $s$ gives
\begin{equation}\label{eq:quadratic-s}
k(n-k) = 2(n-k)(s-1) + (n+1)(s-1)^2
\end{equation}
\begin{itemize}
    \item If $k_1 = k_2$, then $(s-1)^2 = k_1 - b \in \mathbb{Z}$. Equation \eqref{eq:quadratic-s} now shows that $s-1$ is rational, hence an integer.
    \item If $k_1 \ne k_2$, then they are the two roots of \eqref{eq:quadratic-s} as a quadratic in $k$, hence $k_1 + k_2 = n + 2(s-1)$ and $(k_1 - k_2)^2 = n(n - 4s(s-1))$. Thus $2(s-1) \in \mathbb{Z}$. Substituting into \eqref{eq:distance} yields $b = (s-1)(s+2)$, so $s$ cannot be half-integer, hence it is an integer. $\qed$
\end{itemize}

\medskip

\begin{theorem}\label{thm:two-point}
For $n\ge2$, $\dim_2(\{n, 2\}) = n-1$ if and only if there exist integers $s\ge2$ and $k\ge s^2$ such that
\begin{equation}\label{eq:n-explicit}
n=k+(s-1)^2+\frac{s^2(s-1)^2}{k-s^2+1}
\end{equation}
\end{theorem}

The first values of $n$ for which $\dim_2(\{n, 2\})=n-1$ are
$$8, 9, 24, 25, 27, 32, \dots$$

\textit{Proof}. Lemma~\ref{lem:lrs-integrality} gives an integer LRS ratio $s \ge 2$. For either neighborhood size $k$, equation \eqref{eq:quadratic-s} gives
\begin{equation}\label{eq:n-explicit-rewritten}
n(k-s^2+1)=(k-s+1)^2
\end{equation}

It follows that $k > s^2 - 1$, therefore $k \ge s^2$. Dividing and expanding gives \eqref{eq:n-explicit}.

This condition is also sufficient. Suppose that $s$ and $k$ satisfy the conditions. Set $k_1 = k_2 = k$ and $b = k - (s-1)^2$. Let us show that we can choose two $k$-subsets of $[n]$ with intersection size $b$. This requires $b \ge 0$ and $2k - b \le n$.

Equation \eqref{eq:n-explicit} gives $k>(s-1)^2$ and $n-k>(s-1)^2$. These inequalities establish the required conditions. $\qed$

\medskip

Theorem~\ref{thm:two-point} is similar to Theorem 3.1(2) in \cite{NS}, but requiring $\|q_1 - q_2\| = 1$ forces the LRS ratio to be an integer, therefore it also gives sufficiency.

\subsection{Value of $\dim_2(\{n, n\})$}

The conditions of Theorem~\ref{thm:two-point} for $\dim_2(\{n, 2\}) = n-1$ can be generalized to constructions with more than two additional points.

\begin{theorem}\label{thm:two-clique-characterization}
For $n \ge 2$,
$\dim_2(\{n, n\}) = n-1$ if and only if there exist integers $s\ge2$ and $1 \le k_1, k_2 \le n-1$ satisfying \eqref{eq:quadratic-s} and $n$ subsets $N_1, \dots, N_n \subseteq [n]$ of size either $k_1$ or $k_2$ whose pairwise intersections for $i\ne j$ satisfy
$$
|N_i\cap N_j|=
\begin{cases}
k-(s-1)^2, & |N_i|=|N_j|=k\\
(s-1)(s+2), & |N_i|\ne|N_j|
\end{cases}
$$
\end{theorem}

\textit{Proof}. The pairwise intersection condition follows from Lemmas~\ref{lem:simplex-extension} and~\ref{lem:lrs-integrality}.

To show sufficiency, let $p_1, \dots, p_n$ be a unit simplex in $\mathbb{R}^{n-1}$ centered at $0$. Define $q_1, \dots, q_n$ by
$$q_j = \frac{1}{s - 1} \sum_{i\in N_j} p_i$$

Then $q_1, \dots, q_n$ also form a unit simplex, and all $2n$ points form a two-distance set.

Suppose that all $N_i$ are the same size $k$. Then all $q_j$ have the same squared norm $(n - 1)/2n$. However, the simplex identity yields
$$\|q_j\|^2 + \frac{n-1}{2n} = \frac{1}{n} \sum_{i=1}^n \|q_j - p_i\|^2 \ge 1$$
which is a contradiction. Therefore, two distinct values $k_1, k_2$ are required. $\qed$

\medskip

We can derive more specific conditions. First, note that Theorem~\ref{thm:two-clique-characterization} applies to either clique. Transposing the incidence matrix $A$ of $N_1, \dots, N_n$ gives subsets $N'_1, \dots, N'_n$ satisfying the same conditions. These subsets are the neighborhoods in the opposite clique, and their sizes are the degrees of the vertices, excluding the edges of the cliques.

Let $c_1, c_2$ be the numbers of vertices of degrees $k_1, k_2$, respectively, in each clique, so $c_1+c_2=n$. Consider a vertex $i$ with degree $k_1$; let it be connected to $t$ vertices with the same degree and $k_1 - t$ vertices with the other degree.

Summing the degrees of its neighbors gives
$$t k_1 + (k_1 - t) k_2 = \sum_{j=1}^n |N_i \cap N_j| = k_1 + (c_1 - 1) (k_1 - (s-1)^2) + (n - c_1) (s-1)(s+2)$$

Simplifying this equation using \eqref{eq:quadratic-s}, we get
$$t (k_1 - k_2) = c_1 (k_1 - (s-1)(2s+1)) + n(s-1)$$

Thus $t$ is fixed; denote its value by $t_1$. It must be an integer satisfying $\max(0, k_1 - c_2) \le t_1 \le \min(k_1, c_1)$. Define $t_2$ analogously for a vertex of degree $k_2$.

In addition, $t_1$ and $t_2$ must satisfy 
$$c_1 (k_1 - t_1) = c_2 (k_2 - t_2)$$

The first triples $(n,s,c_1)$ satisfying these conditions, with $k_1>k_2$, are
$$(32,3,16), (252,8,126), (252,8,168), (405,10,135), (405,10,324), \dots$$

\medskip

\begin{theorem}\label{thm:squarefree}
If $n\ge2$ is squarefree, then $\dim_2(\{n, n\}) = n$.
\end{theorem}

\textit{Proof}. Let us show $\dim_2(\{n, 2\}) = n$. Theorem~\ref{thm:two-point} gives us \eqref{eq:n-explicit-rewritten}. Since $n$ is squarefree, $n \mid (k-s+1)^2$ implies $n \mid k-s+1$, whereas $0 < k-s+1 < n$. $\qed$

\medskip

At the same time, there are infinitely many candidates satisfying the stated conditions. For an integer $h\ge2$, take
$$n = 4h^2(h^2-2),\, s = h^2-1,\, c_1 = c_2 = 2h^2(h^2-2)$$
$$k_{1,2}=(h^2-2)(2h^2+1\pm2h),\, t_{1,2}=(h^2-2)(h^2\pm2h)$$

Values of $n$ in this family are $32, 252, 896, 2300, \dots$

\medskip

\begin{theorem}\label{thm:n32}
For $2 \le n \le 251$, $\dim_2(\{n, n\}) = n - 1$ if and only if $n = 32$.
\end{theorem}

\textit{Proof}. The only candidate has $n = 32$, $s = 3$, $c_1 = c_2 = 16$, $k_1 = 26$, $k_2 = 10$.

There exists a symmetric 2-design with parameters $(16, 10, 6)$. Consider the subsets $B_1, \dots, B_{16} \subset \{1, \dots, 16\}$ and $B'_1, \dots, B'_{16} \subset \{17, \dots, 32\}$ corresponding to that design.

Define
$$
N_i = \begin{cases}
B_i, & 1 \le i \le 16 \\
[16] \cup B'_{i-16}, & \text{otherwise}
\end{cases}
$$

It is straightforward to check that the conditions of Theorem~\ref{thm:two-clique-characterization} are satisfied. Therefore, $\dim_2(\{32, 32\}) = 31$. $\qed$

The complements of $N_i$ form a multiplicative design found in \cite{vanDamSpence}. For $n = 252$ and other candidates, we do not know whether there exist designs that satisfy the necessary conditions.

\section{Behavior of $\dim_2(\{n_1, \dots, n_c\})$}

Write $\{n^c\}$ for $\{n, \dots, n\}$ with $c$ entries.

\subsection{Trivial upper bound}

\begin{theorem}\label{thm:multi-clique-upper}
For $n \ge c \ge 2$, $\dim_2(\{n^c\}) \le n + c - 2$.
\end{theorem}

\textit{Proof}. As in the proof of Theorem~\ref{thm:two-clique-upper}, consider $K_n \square K_c$.

Let $p_1,\dots,p_n \in \mathbb{R}^{n-1}$ and $r_1,\dots,r_c \in \mathbb{R}^{c-1}$ be two unit
simplices. Define $nc$ points by
$$x_{ij}=p_i\oplus r_j\in\mathbb R^{n+c-2}$$
$$\|x_{ij} - x_{i'j'}\| = \begin{cases}
1, & i = i' \text{ or } j = j' \\
\sqrt{2}, & \text{otherwise} \\
\end{cases}$$

The largest clique of the short-distance graph has size $\max(n,c)$. Therefore, for $n \ge c$, $\theta(K_n \square K_c) = c$. $\qed$

\medskip

As in the case $c = 2$, Theorem~\ref{thm:multi-clique-upper} also gives an upper bound $\dim_2(\{n_1, \dots, n_c\}) \le \max\{n_i\} + c - 2$ when $\max\{n_i\} \ge c$. However, neither one is always sharp, as illustrated in the following figures:

\begin{figure}[H]
\centering
\begin{tabular}{c c c}

\begin{tabu}{ |c|c|c|c| }
\hline
\multicolumn{4}{|c|}{$n=3$} \\\hline\hline
\diagbox[innerleftsep=1pt,innerrightsep=1pt,height=.7cm,width=.7cm]{$m$}{$k$} & $1$ & $2$ & $3$ \\ \hline
$1$ & $3$ & $3$ & $4$ \\ \hline
$2$ & $3$ & $4$ & $4$ \\ \hline
$3$ & $4$ & $4$ & $4$ \\ \hline
\end{tabu}

&

\begin{tabu}{ |c|c|c|c|c| }
\hline
\multicolumn{5}{|c|}{$n=4$} \\\hline\hline
\diagbox[innerleftsep=1pt,innerrightsep=1pt,height=.7cm,width=.7cm]{$m$}{$k$} & $1$ & $2$ & $3$ & $4$ \\ \hline
$1$ & $4$ & $4$ & $4$ & $5$ \\ \hline
$2$ & $4$ & $4$ & $4$ & $5$ \\ \hline
$3$ & $4$ & $4$ & $4$ & $5$ \\ \hline
$4$ & $5$ & $5$ & $5$ & $5$ \\ \hline
\end{tabu}

&

\begin{tabu}{ |c|c|c|c|c|c| }
\hline
\multicolumn{6}{|c|}{$n=5$} \\\hline\hline
\diagbox[innerleftsep=1pt,innerrightsep=1pt,height=.7cm,width=.7cm]{$m$}{$k$} & $1$ & $2$ & $3$ & $4$ & $5$ \\ \hline
$1$ & $4$ & $5$ & $5$ & $5$ & $5$ \\ \hline
$2$ & $5$ & $5$ & $5$ & $5$ & $5$ \\ \hline
$3$ & $5$ & $5$ & $5$ & $5$ & $5$ \\ \hline
$4$ & $5$ & $5$ & $5$ & $5$ & $6$ \\ \hline
$5$ & $5$ & $5$ & $5$ & $6$ & $6$ \\ \hline
\end{tabu}

\end{tabular}
\caption{Exact values of $\dim_2(\{n, m, k\})$ for $n, m, k \le 5$}
\label{exact-nmk}
\end{figure}

\begin{figure}[H]
\centering
\begin{tabu} to 0.6\textwidth { |c|*{6}{X[c,m]|} }
\hline
$n$ & 3 & 4 & 5 & 6 & 7 & 8 \\ \hline
$\dim_2(\{n, n, n\})$ & 4 & 5 & 6 & 6 & 8 & 8 \\ \hline
$\dim_2(\{n+1, n, n\})$ & 4 & 5 & 6 & 7 & 8 & 8 \\ \hline
\end{tabu}
\caption{Exact values of $\dim_2(\{n, n, n\})$ and $\dim_2(\{n+1, n, n\})$ for $n \le 8$}
\label{exact-nnn}
\end{figure}

Notably, $\dim_2(\{6, 6, 6\}) = 6$ is the smallest example in which the $K_n \square K_3$ construction is suboptimal.

\subsection{Line graph upper bound}

A specific class of two-distance sets can be obtained as follows. Consider a simple graph $H$ on $n$ vertices. For each edge $\{u,v\} \in E(H)$, define
$$x_{\{u,v\}} = \frac{e_u + e_v}{\sqrt{2}} \in \mathbb{R}^n$$

$$
\|x_{\{u,v\}}-x_{\{u',v'\}}\|=
\begin{cases}
1, & |\{u, v\}\cap \{u', v'\}|=1\\
\sqrt{2}, & |\{u, v\}\cap \{u', v'\}|=0
\end{cases}
$$

These points lie in the affine hyperplane $\sum_i x_i=\sqrt2$, so they form a two-distance set in a space of dimension at most $n-1$. Its short-distance graph is the line graph $L(H)$.

In particular, the line graph of $K_{d+1}$ gives a two-distance set of size $\frac{d(d+1)}{2}$, which is the largest spherical two-distance set in $\mathbb{R}^d$ for many values of $d$ \cite{GY}.

In this construction, edges incident to the same vertex correspond to cliques in $L(H)$; matchings correspond to independent sets in $L(H)$.

\medskip

\begin{theorem}\label{thm:multi-clique-better-upper}
For $c \ge 2$ and $n\ge c+\lfloor(c-1)/2\rfloor$, $\dim_2(\{n^c\})\le n+\lfloor c/2\rfloor$.
\end{theorem}

\textit{Proof}. Consider the two-distance set represented by the following graph $H$:

Set $\ell = \lfloor (c-1)/2 \rfloor$. Let $u_0, \dots, u_{c-1}, v_1, \dots, v_{n-\ell}$ be its vertices. Define
$$C_i=
\{v_j \mid 1\le j\le n-\ell\}\cup\{u_{(i+r) \bmod c} \mid 1\le r\le \ell\}$$

Add edges from $u_i$ to all vertices in $C_i$. Since $2\ell < c$, these edge sets are disjoint. Thus the vertices of $L(H)$ can be partitioned into $c$ cliques of size $n$.

On the other hand, the edges $\{u_i, v_{i+1}\}$, $0\le i<c$, form a matching of size $c$. Therefore, $\theta(L(H)) = c$.

The initial graph has $n - \ell + c = n + \lfloor c/2 \rfloor + 1$ vertices, so $\dim_2(L(H)) \le n + \lfloor c/2 \rfloor$. $\qed$

\section{Concluding remarks}

The introduced function is related to an entire class of extremal two-distance constructions. Unresolved questions about its behavior include:

\begin{itemize}
    \item Is $\displaystyle \liminf_{n\to\infty} (\dim_2(\{n, n\}) - n) = -1$?
    \item Is $\dim_2(\{n^c\}) = n - 1$ for some $n$, $c \ge 3$?
    \item What are $\displaystyle \liminf_{n\to\infty} (\dim_2(\{n^c\}) - n)$ and $\displaystyle \limsup_{n\to\infty} (\dim_2(\{n^c\}) - n)$?
\end{itemize}

We are also interested in the complete characterization of $\dim_2(\{n, m\})$. Specifically, one may consider the smallest value of $m$ for which $\dim_2(\{n, m\}) = n$, as a function of $n$. Its behavior is yet to be examined as well.

\end{document}